\documentclass{amsart}

\usepackage{tikz-cd}
\usepackage{amsfonts, graphicx, rotating, ctable}
\usepackage{amssymb}
\usepackage[hidelinks]{hyperref}
\usepackage{changepage}
\usepackage{mathtools}
\usepackage{comment}
\usepackage{relsize}
\usepackage{xcolor}
\usepackage[normalem]{ulem}
\usepackage{float}

\makeatletter
\@namedef{subjclassname@2020}{\textup{2020} Mathematics Subject Classification}
\makeatother

\newtheorem{theorem}{Theorem}[section]
\newtheorem{lemma}[theorem]{Lemma}
\newtheorem{corollary}[theorem]{Corollary}
\newtheorem{proposition}[theorem]{Proposition}

\theoremstyle{definition}

\theoremstyle{remark}
\newtheorem{remark}[theorem]{Remark}

\numberwithin{equation}{section}


\newcommand{\R}{\mathbb R}

\newcommand{\Z}{\mathbb Z}

\newcommand{\gr}{\widetilde G}
\newcommand{\w}{\widetilde w}

\newcommand{\charrank}{\operatorname{charrank}}
\newcommand{\lm}{\operatorname{LM}}

\newcommand{\cl}{\operatorname{cl}}

\newcommand{\cat}{\operatorname{cat}}

\renewcommand{\le}{\leqslant}
\renewcommand{\ge}{\geqslant}

\begin{document}

\title{Cup-length of oriented Grassmann manifolds $\widetilde G_{n,4}$}

\author[A. Suboti\' c]{Antonije Suboti\' c}
\address{University of Belgrade,
  Faculty of mathematics,
  Studentski trg 16,
  Belgrade,
  Serbia}
\email{antonije.subotic@matf.bg.ac.rs}

\subjclass[2020]{55R40, 55M30}

\keywords{oriented Grassmann manifolds, cup-length}

\begin{abstract}
In this paper we calculate the exact value of the $\Z_2$-cup-length of the Grassmann manifold $\widetilde G_{n,4}$ of oriented $4$-planes in $\mathbb R^n$ for all $n\ge 4$.
\end{abstract}

\maketitle

\section{Introduction}
\label{sec:introduction}

Let $X$ be a topological space and let $R$ be a commutative ring. The $R$\emph{-cup-length}, denoted by $\cl_R(X)$, is the supremum over all nonnegative integers $m$ for which there exist cohomology classes $x_1, \dots , x_m \in H^{*}(X; R)$ of positive degree such that their product $x_1 \smile \dots \smile x_m$ is nonzero. The notion of $R$-cup-length is intimately connected with the Lusternik--Schnirelmann category $\cat(X)$ of the space $X$. Namely, for any commutative ring $R$, we have $\cat(X) \ge 1 + \cl_R(X)$. Although this inequality provides an effective way of obtaining lower bounds for the category $\cat(X)$, determining the exact value of the Lusternik–Schnirelmann category remains a difficult problem, even for many classical spaces.

Denote by $G_{n,k}$ the Grassmann manifold of $k$-dimensional subspaces of $\R^n$. The computation of the $\Z_2$-cup-length for the ring $H^{*}(G_{n,k})$ has been studied extensively. Among the earliest contributions to this problem are the results of Berstein \cite{Berstein} and Hiller \cite{Hiller}. In \cite{Stong}, Stong determined the value $\cl_{\Z_2}(G_{n,k})$, along with the heights of the first Stiefel--Whitney class (of the canonical $k$-plane bundle over $G_{n,k}$), for $k \le 4$. For $k=5$, Dutta and Khare \cite{DuttaKhare} found the height of the second Stiefel--Whitney class and used it to determine $\cl_{\Z_2}(G_{n,5})$ in some cases.

When it comes to Grassmann manifolds $\gr_{n,k}$ of \textit{oriented} $k$-dimensional subspaces of $\R^n$, the situation is more complicated. 
However, for $k=1$ and $k=2$ we have the full desription of the cohomology rings of $\gr_{n,1}$ and $\gr_{n,2}$, and consequently the exact values of the $\Z_2$-cup-length. Namely, $\gr_{n,1}$ is just the sphere $S^{n-1}$, which implies $\cl_{\Z_2}(\gr_{n,1}) = 1$ for $n \ge 2$. It is also known that $\cl_{\Z_2}(\gr_{n,2}) = \lfloor n/2 \rfloor$, for $n \ge 4$ (see \cite[Theorem 3.6]{KorbasRusin}).

A conjecture on the value of $\cl_{\Z_2}(\gr_{n,3})$ was proposed by Fukaya \cite{Fukaya}. Subsequently, there were several papers confirming the conjecture in specific cases (see \cite{Korbas, Zoki, Korbas2010, Rusin2017, KorbasRusin}), and it was fully resolved in \cite{CP-cl}.

In the case $k=4$, $\cl_{\Z_2}(\gr_{n,4})$ was computed in the cases $n \in \{2^t, 2^t-1, 2^t-2\}$ ($t \ge 4$) by Rusin \cite{Rusin}; the case $n = 2^t +1$ was computed in \cite{JOPS}.

The main result of this paper is the following theorem, which gives the exact value of $\cl_{\Z_2}(\gr_{n,4})$ for $n \ge 17$.

\begin{theorem}\label{thm:glavna_teorema}
   Let $n \ge 17$ be a fixed integer. If $t \ge 4$ is the integer satisfying $2^t +1\le n \le 2^{t+1}$, we have
   \[
   \operatorname{cl}_{\Z_2}(\widetilde G_{n,4}) = 
        \begin{cases}
        2^t+2^{t-2}-4,
        & 2^t+1\le n\le 2^t+2^{t-3},\\[2mm]
        2^t+2^{h+1}+j-3,
        & \begin{aligned}
          n&=2^t+2^h+j+1,\\
          &\hspace{-5.5pt}t-3\le h\le t-1,\ \ 0\le j\le 2^h-1.
        \end{aligned}
        \end{cases}
   \]
\end{theorem}

For the sake of completeness, in Table \ref{tab:table1} we list the values of $\cl(\gr_{n,4})$ for $4 \le n\le 16$. Those results were checked by using the software SageMath \cite{Sage}.

\bigskip

\begin{table}[H]
    \centering
    \begin{tabular}{|c|c|c|c|c|c|c|c|c|c|c|c|c|c|c|c|c|c|c|}
        \hline
        $n$ &4&5&6&7&8&9&10&11&12&13&14&15&16\\
        \hline
        $\cl(\gr_{n,4})$& 0&1&3&5&6&6&7&9&10&13&14&15&16\\
        \hline
    \end{tabular}
    \medskip
    \caption{}
    \label{tab:table1}
\end{table}

\vspace{-0.2cm}

The paper is organized as follows. In Section \ref{sec:prelim} we review some basic facts concerning the cohomology algebra $H^{*}(\gr_{n,k})$ along with some properties regarding the special case $k = 4$. Section \ref{sec:cup_length} computes the exact value of the cup-length of the subalgebra of $H^{*}(\gr_{n,4};\Z_2)$ generated by the Stiefel--Whitney classes $\w_2, \w_3$ and $\w_4$ of the canonical $4$-dimensional vector bundle $\widetilde{\gamma}_{n,4}$ over $\gr_{n,4}$. In Section \ref{sec:mainthm} we prove Theorem \ref{thm:glavna_teorema} by applying the results from Section \ref{sec:cup_length}.

Throughout the rest of the paper we will be working with the $\Z_2$ coefficients in cohomology, so we will abbreviate $H^{*}(\gr_{n,k}; \Z_2)$  to $H^{*}(\gr_{n,k})$.

\section{Preliminaries}
\label{sec:prelim}

\subsection{Background on the cohomology algebra $H^*(\gr_{n,k})$}

Let $k \ge 3$ and $n \ge 2k$ be integers. Denote by $\widetilde{\gamma}_{n,k}$ the canonical $k$-plane vector bundle over $\gr_{n,k}$, and write $\w_i:=w_i(\widetilde{\gamma}_{n,k})$ for its Stiefel--Whitney classes for $2 \le i \le k$ ($w_1(\widetilde{\gamma}_{n,k}) =0$ since $\widetilde{\gamma}_{n,k}$ is orientable). Let $W_{n,k}$ be the subalgebra of $H^{*}(\gr_{n,k})$ generated by the classes $\w_i$ for $2 \le i \le k$. The description of $W_{n,k}$ is well known (see e.g. \cite{Fukaya}). Namely, 

\begin{equation}\label{eq:subalgebra}
W_{n,k} \cong \frac{\mathbb \Z_2[w_2,\dots,w_k]}{I_{n,k}},
\end{equation}

where $I_{n,k}$ is the ideal generated by the polynomials $g^{(k)}_{n-k+1}, \dots, g^{(k)}_n$, defined by   
\begin{equation}\label{eq:power_series}
(1+w_2+\cdots+w_k)(g_0^{(k)}+g_1^{(k)}+g_2^{(k)}+\cdots)=1.
\end{equation}

Via the isomorphism (\ref{eq:subalgebra}) the coset of $w_i$ in the quotient $\Z_2[w_2, \dots , w_k]/I_{n,k}$ corresponds to the class $\w_i$ for $2 \le i \le k$ (the grading on $\Z_2[w_2, \dots , w_k]$ is such that the degree of $w_i$ is $i$). Hence, we have the following equivalence
\[
    P(w_2, \dots, w_k) \in I_{n,k} \  \Longleftrightarrow  \ P(\w_2, \dots, \w_k) = 0 \ \text{in} \ H^{*}(\gr_{n,k}),
\]
where $P \in \Z_2[w_2, \dots , w_k]$. This fact we use throughout the paper.

$W_{n,k}$ is actually the image of the map $p^{*}: H^{*}(G_{n,k}) \to H^{*}(\gr_{n,k})$ induced by the canonical $2$-fold covering $p: \gr_{n,k} \to G_{n,k}$ (see e.g. \cite[p. 197]{CP}). We recall an important property of the subring $\operatorname{Im}(p^{*}) = W_{n,k}$ (see e.g. \cite[Equation (2.5)]{Rusin}:
\begin{equation}\label{eq:subring}
 W_{n,k} \cap H^{\operatorname{\dim(\gr_{n,k}})}(\gr_{n,k}) = 0.
\end{equation}

The following two relations are obvious consequences of (\ref{eq:power_series}):

\begin{equation}\label{eq: explicitly_g}
		g_r^{(k)} = \sum_{2a_2+\cdots +ka_k = r} \binom{a_2+\cdots +a_k}{a_2}\cdots\binom{a_{k-1} + a_k}{a_{k-1}}\,  w_2^{a_2}\cdots w_k^{a_k},\quad r\ge0
	\end{equation}

\begin{equation}\label{eq:recurence_g}
  g_r^{(k)} = w_2 g^{(k)}_{r-2} + \cdots + w_k g^{(k)}_{r-k}, \quad r\ge k.
\end{equation}

The following relation is straightforward from (\ref{eq:recurence_g}):

\begin{equation}\label{eq:g_inI}
    g_r^{(k)}\in I_{n,k} \quad \mbox{ for all } r\ge n-k+1.
\end{equation}

In particular, by (\ref{eq:g_inI}), the set of generators $\{g_{n-k+2}^{(k)}, \dots, g_{n+1}^{(k)}\}$ of $I_{n+1, k}$ is a subset of $I_{n,k}$. Therefore, the sequence of ideals $I_{n,k}$ decreases with $n$.

We now present a useful fact concerning the polynomials $g^{(4)}_r$ that will be of great importance throughout the paper. Namely, polynomials $g^{(4)}_{2^t-3+2^i}$, for $0 \le i \le t-1$, do not depend on $w_4$ (see \cite[Lemma 4.6]{CJP}). From (\ref{eq: explicitly_g}) it is obvious that $g_r^{(3)}$ is the reduction of $g_{r}^{(4)}$ modulo $w_4$, which yields

\begin{equation}\label{eq:3=4}
g_{2^t-3+2^i}^{(4)}=g_{2^t-3+2^i}^{(3)}\quad \mbox{ for } 0 \le i \le t-1.
\end{equation}

The key connections between the ideals $I_{2^t,3}$ and $I_{2^t,4}$ are established through the following two lemmas.

\begin{lemma}[{\cite[Lemma 2.5]{JOPS}}]\label{lem:utapanje}
    For all $t\ge3$ one has $I_{2^t,3}=I_{2^t,4}\cap\mathbb Z_2[w_2,w_3]$.
\end{lemma}

\begin{lemma}[{\cite[Lemma 2.6]{JOPS}}]\label{lem: Vuk}
    If $p_j\in\mathbb Z_2[w_2,w_3]$, $0\le j\le2^{t-2}-1$, $t\ge 3$,  then
    \[\sum_{j=0}^{2^{t-2}-1}p_jw_4^j\in I_{2^t,4} \quad \Longleftrightarrow \quad p_j\in I_{2^t,3} \mbox{ for all } j\in\{0,1,\ldots,2^{t-2}-1\}.\]
\end{lemma}

Throughout the paper, we will be working with the lexicographic monomial order on $\mathbb{\Z}_2[w_2, w_3, w_4]$, given by $w_4 > w_2 > w_3$. For a nonzero polynomial $f \in \Z_2[w_2, w_3, w_4]$,  if $f$ contains a monomial $m$ divisible by $\operatorname{LM}(g)$ for some polynomial $g$, we say that \emph{reducing $f$ via $g$} is the operation of replacing $f$ with
\[
f + \frac{m}{\operatorname{LM}(g)}\hspace{0.8pt} g.
\]
Moreover, if $g \in I_{n,4}$, we have that  $f \notin I_{n,4}$ if and only if its reduction is not in $I_{n,4}$.

From now on, we abbreviate $g^{(4)}_r$ to $g_r$. The leading monomials for $g_{2^t-3+2^i}$ are given by 
\begin{equation}\label{eq:vodeci}\operatorname{LM}(g_{2^t-3+2^i}) = w_2^{2^{t-1}-2^i}w_3^{2^i-1}, \quad 0 \le i \le t-1.\end{equation}
(see \cite[Proposition 3.4]{CP}).

For the polynomial $g_{2^t}$ we will need some information about its first few monomials. In order to gather this knowledge,  we recall the identity (see \cite[equation (4.6)]{CJP})
\begin{equation}\label{eq:2r+3}
    w_3g_r^2 = g_{2r+3} \qquad \text{for all } r \ge -3, 
\end{equation}
and prove the following lemma.

\begin{lemma}\label{lem:opic_g_2t}
   Let $t \ge 4$. The first three leading monomials of $g_{2^t}$ are
   \[
   X(t) = w_4^{2^{t-2}}, \ Y(t)=w_2^{2^{t-2}} w_4^{2^{t-3}}, \text{ and} \ Z(t) =w_2^{2^{t-2}+2^{t-3}}w_4^{2^{t-4}},
   \]
   respectively.
\end{lemma}

\begin{proof}
    We prove this by induction on $t$. For $t = 4$, we can calculate by hand the polynomial 
    $$g_{16} =w_4^4 + w_2^4w_4^4+w_2^6w_4 + w_3^4w_4+w_2^8+w_2^5w_3^2+w_2^2w_3^4,$$ 
    and see that we have $w_4^4, w_2^4w_4^2$, and $w_2^6w_4$ as the first three leading monomials. This completes the base case.

    For $t > 4$, suppose that 
    \[
   X(t) = w_4^{2^{t-2}}, \ Y(t)=w_2^{2^{t-2}} w_4^{2^{t-3}}, \text{ and} \ Z(t) =w_2^{2^{t-2}+2^{t-3}}w_4^{2^{t-4}}.
   \]
    If we apply (\ref{eq:2r+3}) for $r = 2^{t}$, we get $w_3g_{2^t}^2 = g_{2^{t+1}+3}$. Also,  by (\ref{eq:recurence_g}) we have $g_{2^{t+1}+3} = w_2g_{2^{t+1}+1} + w_3g_{2^{t+1}} + w_4g_{2^{t+1}-1}$. Combining these two observations yields
    \[
    w_3g_{2^t}^2 = w_2g_{2^{t+1}+1} + w_3g_{2^{t+1}} + w_4g_{2^{t+1}-1}.
    \]
    Polynomials $g_{2^{t+1}+1}$ and $g_{2^{t+1}-1}$ do not depend on $w_4$ (see (\ref{eq:3=4})), so, $w_3g_{2^t}^2$ and $w_3g_{2^{t+1}}$, and consequently $g_{2^t}^2$ and $g_{2^{t+1}}$, have the same first three leading monomials (since those monomials are divisible by $w_4^2$). Therefore, $X(t+1) = X(t)^2 = w_4^{2^{t-1}}$, $Y(t+1) = Y(t)^2=w_2^{2^{t-1}} w_4^{2^{t-2}}$, and $Z(t+1) = Z(t)^2 = w_2^{2^{t-1}+2^{t-2}}w_4^{2^{t-3}}$, which completes the induction step, and the whole proof.
\end{proof}

\begin{remark}\label{rem:tritacke} To emphasize a first few leading monomials of $f \in \Z_2[w_2, w_3, w_4]$, in some cases throughout the paper, instead of $f$, we may write only its first few monomials followed by an ellipsis. For instance, instead of $g_{2^t}$, we may write
\[
 w_4^{2^{t-2}}+ w_2^{2^{t-2}}w_4^{2^{t-3}} + w_2^{2^{t-2}+2^{t-3}}w_4^{2^{t-4}}+ \cdots,
\]
or in more compact way
\[
   X(t) + Y(t) + Z(t) + \cdots.
\]
\end{remark}

 The characteristic rank of $\widetilde\gamma_{n,k}$ is defined as the maximal integer $s$ such that $H^j(\gr_{n,k})\subseteq {W}_{n,k}$ for all $j\in\{0,1,\ldots,s\}$.  The values of characteristic rank of $\widetilde{\gamma}_{n,4}$ were calculated in \cite{bane-marko}. After a slight adjustment of notation, we recall the following theorem.

\begin{theorem}[\cite{bane-marko}, Theorem 6.6]\label{thm:rank} Let $n \ge 8$ be an integer. If $t \ge 2$ is the unique integer such that $2^{t}<n\le 2^{t+1}$, then
\[
\charrank(\widetilde{\gamma}_{n,4}) = \min\{4n - 3 \cdot 2^{t} - 5, 2^{t+1} - 5\}.
\]
\end{theorem}

For an element $\w_2^b\w_3^c\w_4^d \neq 0$ in $H^{*}(\gr_{n,4})$, where $b, c $ and $d$ are some nonnegative integers, by Poincar\'e duality, there is a class $y \in H^{\dim(\gr_{n,4})-2b-3c-4d}$ such that $\w_2^b\w_3^c\w_4^dy \neq 0$ in $H^{*}(\gr_{n,4})$. By (\ref{eq:subring}), we have $y \notin W_n$, so $y \ge \charrank(\widetilde{\gamma}_{n,4})+1$. This implies the following useful inequality.
\begin{equation}\label{eq:ponekareova_dualnost}
2b + 3c+4d \le \dim(\gr_{n,4}) - \charrank(\widetilde{\gamma}_{n,4}) -1.
\end{equation}

\section{Cup-length of $W_{n,4}$}
\label{sec:cup_length}

We now focus on the case $k = 4$, so we will abbreviate $W_{n,4}$ to $W_n$ and $I_{n,4}$ to $I_n$. By $\cl(W_n)$ we denote $\max\{b+c+d \ | \ \w_2^b\w_3^c\w_4^d \neq 0 \text{ in } H^{*}(\gr_{n,4}) \}$ and call it the \textit{cup-length} of the subalgebra $W_n$. Our aim is to find the exact value of $\cl(W_n)$.

We start by the following lemma, that will have a crucial role in drastically reducing the number of identities that need to be checked in order to obtain both the lower and upper bounds on $\cl(W_{n,4})$.

\begin{lemma}\label{lem:mnozenje_4}

    Let $n \ge 8$. Then we have
    \[
    w_4I_{n} \subseteq I_{n+1}.
    \]
\end{lemma}

\begin{proof}
    By (\ref{eq:recurence_g}), we have $w_4g_{n-3}=g_{n+1}+w_2g_{n-1}+w_3g_{n-2}$. Also, by (\ref{eq:g_inI}), we know that $g_r \in I_{n+1}$ for $r \ge n-2$. Hence, the following holds:
    \[
    w_4 I_{n}=(w_4g_{n-3},w_4g_{n-2},w_4g_{n-1},w_4g_n)\subseteq I_{n+1}.
    \]
\end{proof}
 Immediately, we get the following corollary.

\begin{corollary}\label{cor:guranje}
    For any $f \in \Z_2[w_2,w_3,w_4]$, we have the implication
    \[
    w_4^k f \notin I_{r+k} \Longrightarrow f \notin I_r,
    \]
    for all $r \ge 8$ and $k \ge 1$.
\end{corollary} 

We now turn to finding the best lower bound for $\cl(W_{n})$.

\subsection{Lower bound for $\cl(W_{n})$} Depending on $n$, we distinguish between cases. Assume $t \ge 4$.

\boxed{\textbf{Case 1: $2^t+1\le n \le 2^t+2^{t-3}$.}}
We claim that 
\begin{equation}\label{eq:zaKraj}
w_2^{2^t-4}w_4^{2^{t-2}-1} \notin I_{n}.
\end{equation}
Since the sequence of ideals $I_n$ decreases with $n$, it is sufficient to show $w_2^{2^t-4}w_4^{2^{t-2}-1} \notin I_{2^t}$. But the last was proved in \cite[Lemma 4.1]{Rusin}. Hence, we have the following.
\begin{corollary}\label{cor:case1_lower}
For $n$ such that $2^t+1\le n \le 2^t+2^{t-3}$, we have
\[
    \cl(W_n) \ge 2^t+2^{t-2}-5.
\]
\end{corollary}

\medskip

\boxed{\textbf{Case 2: $2^t+2^{t-3} +1 \le n \le 2^{t+1}$.}} We can write $n = 2^t+2^{h}+j+1$ for unique integers $h$ and $j$ satisfying $t-3\le h \le t-1$ and $0 \le j \le 2^h-1$. We have the following result.

\begin{proposition}\label{prop:za_kraj_drugi}
    For $n = 2^t+2^h+j+1$, we have
    \[
    w_2^{2^t + 2^{h+1}-4}w_4^j \notin I_{n}.
    \]
\end{proposition}

\begin{proof}

To show that $w_2^{2^t + 2^{h+1}-4}w_4^j\notin I_n$, by Corollary \ref{cor:guranje}, it is sufficient to show 
\begin{equation}\label{eq:dokazi}w_2^{2^t + 2^{h+1}-4}w_4^{2^t-2^h-1} \notin I_{(2^t+2^{h}+j+1)+(2^t-2^h-1-j)} = I_{2^{t+1}}.
\end{equation}

We now prove (\ref{eq:dokazi}) by considering cases depending on $h$.

\uline{Case $h = t-1$.}
This case is trivial, since $w_2^{2^{t+1}-4}w_4^{2^{t-1}-1} \notin I_{2^{t+1}}$ follows from \cite[Lemma 4.1]{Rusin}.

\uline{Case $h = t-2$.} 
Let us recall the first three leading monomials of $g_{2^{t+1}}$ (see Lemma \ref{lem:opic_g_2t}):
\[
   X:=X(t+1) = w_4^{2^{t-1}}, \ Y:=Y(t+1)=w_2^{2^{t-1}} w_4^{2^{t-2}}, \  Z:= Z(t+1) =w_2^{2^{t-1}+2^{t-2}}w_4^{2^{t-3}}.
\]
Now reduce $w_2^{2^t + 2^{t-1}-4}w_4^{2^t-2^{t-2}-1}$ via $g_{2^{t+1}} \in I_{2^{t+1}}$. This leads to the polynomial $P$ given by
\begin{align*}
P = w_2^{2^t + 2^{t-1}-4}w_4^{2^t-2^{t-2}-1} + w_2^{2^t+2^{t-1}-4}w_4^{2^{t-2}-1}(X+Y+\cdots) &= \\
=w_2^{2^{t+1}-4}w_4^{2^{t-1}-1} + \cdots.
\end{align*}
(see Remark \ref{rem:tritacke} for the notation.)

We can write
$P = \displaystyle\sum_{j=0}^{2^{t-1}-1}p_jw_4^j,$
for some polynomials $p_j \in \Z_2[w_2, w_3]$. Notice that $p_{2^{t-1}-1} = w_2^{2^{t+1}-4} \notin I_{2^{t+1},3}$ (see \cite[Theorem 1.2]{CP-cl}), so by Lemma \ref{lem: Vuk}, we get $P \notin I_{2^{t+1}}$, which proves (\ref{eq:dokazi}).

\uline{Case $h = t-3$.} Analogously to the previous case, we reduce $w_2^{2^t+2^{t-2}-4}w_4^{2^t-2^{t-3}-1}$ via $g_{2^{t+1}}$ and obtain
\begin{align*}
P = w_2^{2^t + 2^{t-2}-4}w_4^{2^t-2^{t-3}-1} + w_2^{2^t+2^{t-2}-4}w_4^{3\cdot2^{t-3}-1}(X+Y+Z+\cdots) &= \\
=w_2^{2^{t+1}-2^{t-2}-4}w_4^{2^{t-1}+2^{t-3}-1} + w_2^{2^{t+1}-4}w_4^{2^{t-1}-1}+\cdots.
\end{align*}

If we now reduce $P$ via $g_{2^{t+1}}$, we get
\begin{align*}
Q= P + w_2^{2^{t+1}-2^{t-2}-4}w_4^{2^{t-3}-1}(X+Y+\cdots) &= \\
=w_2^{2^{t+1}-4}w_4^{2^{t-1}-1} +\cdots.
\end{align*}

Analogously to the previous case ($h = t-2$), we have $Q \notin I_{2^{t+1}}$, which proves (\ref{eq:dokazi}), and completes the whole proof.
\end{proof}

We have an immediate corollary.

\begin{corollary}\label{cor:case2_lower}
     For $n = 2^t+2^h+j+1$, we have
    \[
    \cl(W_n) \ge 2^t + 2^{h+1} + j- 4.
    \]
\end{corollary}

We now turn to finding the best upper bound for $\cl(W_{n})$.

\subsection{Upper bound for cup-length of $W_n$} Let $t \ge 4$ and $n \ge 2^t+1$.
For an element $w_2^bw_3^cw_4^d\notin I_{n}$, where $b,c$ and $d$ are some nonnegative integers, we want to obtain some upper bounds on the sum $b + c+ d$. In doing so, we will need the following important lemma.

\begin{lemma}\label{prop:globalna}

For $r$ such that $t-3 \le r \le t$, we have
\[
w_2^bw_3^c \notin I_{2^t+2^r} \Longrightarrow b + c  \le 2^t+2^r-4 .
\]
\end{lemma}

\begin{proof}

The case $r = t$ is trivial, since, by Lemma \ref{lem:utapanje}, we have $I_{2^{t+1},3} \subseteq I_{2^{t+1}}$, and $w_2^bw_3^c \notin I_{2^{t+1},3}$ implies $b + c \le 2^{t+1}-4$ (see \cite[Theorem 1.1, Theorem 5.3]{CP-cl}). 

For $r \le t-1$, the idea is to reduce $w_2^bw_3^c$ via some well chosen polynomials from $I_{2^t+2^{r}}$ of the form $g_{2^k-3+2^\ell}$, where $0 \le \ell \le k-1$, for some $k$ and $\ell$ (by (\ref{eq:3=4}), these polynomials do not depend on $w_4$).

Suppose $w_2^bw_3^c \notin I_{2^t+2^r}$ and $b+c \ge 2^t+2^r-3$.
We know that $g_p \in I_n$, for $p \ge n-3$ (see (\ref{eq:g_inI})). Hence,
\[
g_{2^t-3+2^{t-1}}, g_{2^{t+1}-2}, g_{2^{t+1}-3+2^{r-1}}, g_{2^{t+1}-3+2^{r}} \in I_{2^t+2^r}.
\]
By (\ref{eq:vodeci}), we have
\begin{equation}\label{eq:cetiri_polinoma}
\begin{aligned}
     \quad \lm(g_{2^t-3+2^{t-1}}) = w_3^{2^{t-1}-1}, & \quad  \lm(g_{2^{t+1}-2}) = w_2^{2^t-1}, \\
    \lm(g_{2^{t+1}-3+2^{r-1}}) = w_2^{2^t-2^{r-1}}w_3^{2^{r-1}-1}, & \quad \lm(g_{2^t-3+2^r}) = w_2^{2^{t-1}-2^r}w_3^{2^r-1}.
\end{aligned}
\end{equation}
Let $P$ be the polynomial obtained by completely reducing $w_2^b w_3^c$ via these four polynomials (so that no further reduction by any of them is possible). Obviously, $P \notin I_{2^t+2^r}$.

Let $\lm(P) = w_2^{b_1}w_3^{c_1}$. The important thing to observe is that $2b_1+3c_1 = 2b + 3c$. This follows from the fact that we are working with the homogeneous polynomials, so the reduction via some $g_p$ preserves the degree. Therefore, we have
\begin{equation}\label{eq:dimenzija}
2b_1 +3c_1 = 2b+3c \ge 2(b+c) \ge 2^{t+1}+2^{r+1}-6.
\end{equation}

By the definition of $P$ and (\ref{eq:cetiri_polinoma}), we have $b_1 \le 2^t-2$, $c_1 \le 2^{t-1}-2$ and that at least one of $b_1 \le 2^t-2^{r-1} -1$ and $c_1 \le 2^{r-1}-2$ holds. Hence, we distinguish cases.

\noindent\uline{Case (A): $b_1 \le 2^t-2^{r-1} -1$.} Depending on the value of $r$, we split in two subcases.

\begin{adjustwidth}{20pt}{0pt}
\noindent\uline{Case (A1): $r = t-1$.}
We have 
\[
2b_1 + 3c_1 \le 2(2^t-2^{t-2}-1) + 3(2^{t-1}-2) = 2^{t+1}+2^t-8,
\]
which contradicts (\ref{eq:dimenzija}).

\noindent\uline{Case (A2): $r \in \{t-2, t-3\}$.}\label{case1.2}
We cannot reduce $P$ via $g_{2^t-3+2^r}$, so, by (\ref{eq:cetiri_polinoma}), we have $b_1 \le 2^{t-1}-2^{r}-1$ or $c_1 \le 2^r-2$. Once again, we distinguish cases.
\end{adjustwidth}

\begin{adjustwidth}{40pt}{0pt}
\noindent\uline{Case (A2a): $b_1 \le 2^{t-1}-2^r -1$.}
We have 
\begin{align*}
    \qquad 2b_1 + 3c_1 \le 2(2^{t-1}-2^r-1) + 3(2^{t-1}-2) &= 2^{t+1} + 2^{t-1} - 2^{r+1} - 8 \\
    &\le 2^{t+1} + 2^{t-1} - 8,
\end{align*}
which contradicts (\ref{eq:dimenzija}).

\noindent\uline{Case (A2b): $c_1 \le 2^r -2$.}
We have 
\[2b_1 + 3c_1 \le 2(2^t- 2^{r-1}-1) + 3(2^{r}-2) = 2^{t+1}+2^{r+1}-8,\]
which contradicts (\ref{eq:dimenzija}).
\end{adjustwidth}

\noindent\uline{Case (B): $c_1 \le 2^{r-1}-2$.} We have 
\[2b_1 + 3c_1 \le 2(2^t-2) + 3(2^{r-1}-2) = 2^{t+1}+2^{r+1}-2^{r-1}-10,\]
which contradicts (\ref{eq:dimenzija}).

The proof is now complete.
\end{proof}

We now split cases according to the value of $d$, which allows us to restrict ourselves to certain kinds of monomials $w_2^bw_3^cw_4^d$.

\boxed{\textbf{Case 1: $d = 0$.}} We consider the elements of the form $w_2^bw_3^c \notin I_n$.
 We establish important bounds on $b + c$ for general $n$ through the next two propositions.
\begin{proposition}\label{prop:d=0_case1}
    For $n$ such that $2^t+1 \le n \le 2^ t+ 2^{t-3}$, we have
    \[  w_2^bw_3^c \notin I_n \Longrightarrow b + c \le  2^t+2^{t-2}-5.\]
\end{proposition}
\begin{proof}
    Assume $w_2^bw_3^c \notin I_n$. Since $I_{2^t+2^{t-3}} \subseteq I_n$, we know that $w_2^bw_3^c \notin I_{2^t+2^{t-3}}$. By Lemma \ref{prop:globalna} (for $r = t-3$) we obtain $b + c \le 2^t+ 2^{t-3}-4 \le 2^t+2^{t-2}-5$, which concludes the proof.
\end{proof}

\begin{proposition}\label{prop:d=0_case2}
    For $n = 2^t+2^h+j+1$ $(t-3 \le h \le t-1, 0 \le j \le 2^h-1)$, we have
    \[w_2^bw_3^c \notin I_n \Longrightarrow b + c \le  2^t+2^{h+1}+j-4.\]
\end{proposition}

\begin{proof}
    Assume $w_2^bw_3^c \notin I_n$. Since $I_{2^t+2^{h+1}} \subseteq I_n$, we know that $w_2^bw_3^c \notin I_{2^t+2^{h+1}}$. By Lemma \ref{prop:globalna}, we obtain $b+c \le 2^t+ 2^{h+1}-4 \le 2^t + 2^{h+1}+j-4$, which finishes the proof.
\end{proof}

\boxed{\textbf{Case 2: $d \ge 1$.}} We consider the elements of the form $w_2^bw_3^cw_4^d \notin I_n$, where $d \ge 1$. Depending on the value of $n$, we split into two cases.

\uline{Case $2^t+1\le n \le 2^t+2^{t-3}$.} We claim that 
\begin{equation}\label{eq:implikacija_abc}
w_2^bw_3^cw_4^d\notin I_n \Longrightarrow b + c +d \le 2^t+2^{t-2}-5.
\end{equation}
To show (\ref{eq:implikacija_abc}), let us note that, since the sequence of ideals $I_n$ decreases with $n$, it suffices to prove this claim for $n = 2^t + 2^{t-3}$. We do this in  the following proposition.

\begin{proposition}\label{prop:2^t+2^{t-3}}
    For $n = 2^t + 2^{t-3}$, we have
    \[ w_2^bw_3^cw_4^d \notin I_n \Longrightarrow b + c +d \le 2^t+2^{t-2}-5.\]
\end{proposition}

\begin{proof}
    Suppose $w_2^bw_3^cw_4^d \notin I_n$, and $b + c +d \ge 2^t+2^{t-2}-4$. By Lemma \ref{prop:globalna}, we have $b + c \le 2^t + 2^{t-3}-4$, which implies $d \ge 2^{t-3}$. By Corollary \ref{cor:guranje}, we obtain $w_2^bw_3^cw_4^{d-2^{t-3}} \notin I_{2^t}$. Since $I_{2^t,3} \subseteq I_{2^t}$, we have $w_2^bw_3^c \notin I_{2^t,3}$, so  we know that $b+c \le 2^t-4$ must hold (see \cite[Theorem 1.1, Theorem 5.3]{CP-cl}). This strengthens the lower bound on $d$ to \begin{equation}\label{eq:d_lower}
    d \ge 2^{t-2}. 
    \end{equation}
    By Theorem \ref{thm:rank}, we have $\charrank(\widetilde\gamma_{n,4}) = 2^t + 2^{t-1}-5$, so from (\ref{eq:ponekareova_dualnost}), we get
    \[
    2b+3c+4d \le 4(n-4) - (2^{t}+2^{t-1}-5)-1 = 3 \cdot 2^t -12.
    \]
    Also, from the initial assumption we obtain
    \[
    2b+3c+4d = 2(b+c+d) + c+ 2d \ge 2(2^t+2^{t-2}-4)+2d = 5 \cdot 2^{t-1}-8+2d.
    \]
    Combining the last two inequalities leads to
    \[
    3 \cdot 2^t -12 \ge 5 \cdot 2^{t-1}-8+2d \  \Longrightarrow \  2^{t-2}-2 \ge d, 
    \]
    which contradicts (\ref{eq:d_lower}). This completes the proof.
\end{proof}

\uline{Case $2^t+2^{t-3} + 1\le n \le 2^{t+1}$.} Write $n = 2^t+2^{h}+j+1$ for unique integers $h$ and $j$ satisfying $t-3\le h \le t-1$ and $0 \le j \le 2^h-1$.

\begin{proposition}\label{prop: true}
    For $n = 2^t+2^h+j+1$, we have
    \[
    w_2^bw_3^cw_4^d \notin I_{n} \Longrightarrow b+c+d \le 2^t + 2^{h+1}+j-4.
    \]
\end{proposition}

\begin{proof}

We will show that we can assume that $j = 0$. Let us denote with $P(n)$ the statement that we have to prove
\[
P(n): \left(w_2^bw_3^cw_4^d \notin I_{n} \Longrightarrow b+c+d \le 2^t + 2^{h+1}+j-4.\right)
\]
For fixed $h$ and $n = 2^t + 2^h + j + 1$, for some $0 \le j \le 2^h-2$, we claim  
\[P(n) \Longrightarrow P(n+1).\]
To see why this is true, suppose that $w_2^bw_3^cw_4^d \notin I_{n+1}$ and $P(n)$ is true. Since $d \ge 1$, by Corollary \ref{cor:guranje}, we have $w_2^bw_3^cw_4^{d-1} \notin I_{n}$. But $P(n)$ is true and Proposition \ref{prop:d=0_case2} holds (we need this if $d=1$), so $b + c+ (d-1) \le 2^t + 2^{h+1}+j-4$, i.e., $b + c+ d\le 2^t + 2^{h+1}+j-3$. Hence, $P(n+1)$ is true.
This implies that if we show $P(2^t+2^h+1)$ to be true, we automatically get $P(2^t+2^h+j+1)$ to be true for all $1 \le j \le 2^h-1$, as well.

Therefore, we have reduced the problem to proving $P(2^t+2^h+j+1)$ for $j = 0$. Depending on the value of $h$, we have the following three cases.

\uline{Case $h = t-1$.} Suppose $b + c + d \ge 2^{t+1}-3$. By Theorem \ref{thm:rank}, we know that $\charrank(\widetilde{\gamma}_{n,4}) = 2^{t+1}-5.$ Hence, by (\ref{eq:ponekareova_dualnost}), we have
\[2b + 3c +4d \le 4(n-4)-(2^{t+1}-5)-1 = 2^{t+2}-8.\]
On the other hand, by the initial assumption
\[
2b+3c+4d \ge 2(b+c+d)\ge 2(2^{t+1}-3) = 2^{t+2}  -6,
\]
which is the contradiction. This proves $P(2^t + 2^{t-1}+1)$.

\uline{Case $h = t-2$.} Suppose $b + c + d \ge 2^t+2^{t-1}-3$. Analogously to the previous case, we have the inequalities:
\[2b + 3c +4d \le 4(n-4)-(2^{t+1}-5)-1 = 3\cdot 2^t -8,\]
\[
2b+3c+4d = 2(b+c+d) + c+2d \ge 2(2^t+2^{t-1}-3) = 3 \cdot 2^t  -6,
\]
which is impossible. Therefore, $P(2^t+2^{t-2}+1)$ is true.

\uline{Case $h = t-3$.} Since $d \ge 1$, we have $w_2^bw_3^cw_4^{d-1} \notin I_{n-1} = I_{2^t +2^{t-3}}$, so by Proposition \ref{prop:d=0_case1} (if $d=1$) or Proposition \ref{prop:2^t+2^{t-3}} (if $d>1$), we have $b+c+(d-1) \le 2^t+2^{t-2}-5$, i.e., $b+c+d \le 2^t + 2^{t-2}-4$, which proves $P(2^t+2^{t-3}+1)$, and completes the whole proof.
\end{proof}

If we combine Corollary \ref{cor:case1_lower}, Corollary \ref{cor:case2_lower}, Proposition \ref{prop:d=0_case1}, Proposition \ref{prop:d=0_case2}, equation (\ref{eq:implikacija_abc}) and Proposition \ref{prop: true}, we obtain the following theorem.
\begin{theorem}\label{thm:manje_glavna}
   Let $n \ge 17$ be a fixed integer. If $t \ge 4$ is the integer satisfying $2^t +1\le n \le 2^{t+1}$, we have
   \[
   \operatorname{cl}(W_n) = 
        \begin{cases}
        2^t+2^{t-2}-5,
        & 2^t+1\le n\le 2^t+2^{t-3},\\[2mm]
        2^t+2^{h+1}+j-4,
        & \begin{aligned}
          n&=2^t+2^h+j+1,\\
          &\hspace{-5.5pt}t-3\le h\le t-1,\ \ 0\le j\le 2^h-1.
        \end{aligned}
        \end{cases}
   \]
\end{theorem}

\section{Cup-Length of $\gr_{n,4}$}\label{sec:mainthm}

To prove the main theorem of this paper (Theorem \ref{thm:glavna_teorema}), we just have to show that $\cl(\gr_{n,4}) = \cl(W_n)+1$. The remainder of this section is devoted to showing this identity.

We begin by proving an auxiliary lemma.

\begin{lemma}\label{lem:char_cup_length}
For $n \ge  17$, we have
\[
\cl(W_n) + \charrank(\widetilde{\gamma}_{n,4}) \ge 2n-8.
\]
\end{lemma}

\begin{proof}
    Denote $\chi=\charrank(\widetilde{\gamma}_{n,4})$. Let $t \ge 4$ and  $2^t+1 \le n \le 2^t + 2^{t-2}$. By Theorem \ref{thm:rank}, we have $\chi = 4n - 3\cdot 2^t -5$. Also, from Theorem \ref{thm:manje_glavna}, we have $\cl(W_n) \ge 2^t+2^{t-2}-5$. Hence
    \[
    \cl(W_n) + \chi \ge (2^t + 2^{t-2}-5) + (4n - 3 \cdot 2^t -5) = 4n -2^{t+1}+2^{t-2}-10. 
    \]
    Since $n \ge 2^t+1$, we have $4n -2^{t+1}+2^{t-2}-10 \ge 2n + 2^{t-2}-8 \ge 2n -8$, and we are done.

    For the case $2^t + 2^{t-2} +1 \le n \le 2^{t+1}$, where $n = 2^t+2^h+j+1$, we have $\chi = 2^{t+1}-5$. By Theorem \ref{thm:manje_glavna}, we obtain
    \[
    \cl(W_n) + \chi \ge (2^t + 2^{h+1}+j-4)+ (2^{t+1}-5) = 3 \cdot 2^t + 2^{h+1} +j-9.
    \]
    The right side of the previous equality can be written as
    \[
    3 \cdot 2^t + 2^{h+1} +j-9 = (2^{t+1} + 2^{h+1}+2j -6) + (2^t-j-3) = (2n-8) + (2^t-j-3).
    \]
    But $j \le 2^{t-1}-1$, which implies $2^t-j-3 \ge 2^{t-1} -2 \ge 0$. This finishes the proof.
\end{proof}

\begin{theorem}\label{thm:plus_one}
   Let $n \ge 17$. Then
   \[
   \cl(\gr_{n,4}) = \cl({W}_n)+1.
   \]
\end{theorem}
\begin{proof}
For $t \ge 4$ and $2^t+1 \le n \le 2^t + 2^{t-3}$, by (\ref{eq:zaKraj}), we know $w_2^{2^t-4}w_4^{2^{t-2}-1} \notin I_{n}$, i.e., $\w_2^{2^t-4}\w_4^{2^{t-2}-1} \neq 0$ in $H^{*}(\gr_{n,4})$. The degree of this class is $$(2^{t+1}-8)+(2^t-4)=3\cdot2^t-12 < 4\cdot 2^t-12 = \dim(\gr_{2^t+1,4}) \le \dim(\gr_{n,4}),$$
so by Poincar\'e duality, there is a class $y \in H^{\dim(\gr_{n,4})-3\cdot 2^t-12}(\gr_{n,4})$ with the property  {$\w_2^{2^t-4}\w_4^{2^{t-2}-1}y \neq 0$} in $H^{*}(\gr_{n,4})$. Therefore, $\cl(\gr_{n,4}) \ge \cl(W_n) + 1$.

For $2^t+2^{t-3}+1 \le n \le 2^{t+1}$, by Proposition \ref{prop:za_kraj_drugi}, we know that $\w_2^{2^t + 2^{h+1}-4}\w_4^j \neq 0$ in $H^{*}(\gr_{n,4})$. The degree of this class is $$2^{t+1}+ 2^{h+2} +4j-8 < 4(2^t+2^h+j-3) = \dim(\gr_{n,4}), $$
so once again, by Poincar\'e duality, we derive $\cl(\gr_{n,4}) \ge \cl(W_n) + 1$.

We are left to prove $\cl(\gr_{n,4}) \le \cl({W}_n)+1$. Suppose to the contrary, that there exists a nonzero product $x_1\dots x_py_1\dots y_q$ of classes of positive degree such that $p+q \ge \cl({W_n}) +2$, where $x_1,\dots,x_p\in {W}_{n}$ and $y_1,\ldots,y_q \notin {W}_{n}$. Since $\gr_{n,4}$ is simply connected, $|x_i|\ge2$ for all $1 \le i \le p$. Also, if we denote by $\chi=\charrank(
\widetilde{\gamma}_{n,4})$, we have $|y_j|\ge \chi+1$ for all $1 \le j \le q$. Thus, for the total degree $d$ of the class $x_1\dots x_py_1\dots y_q$, we have
\[d\ge 2p+(\chi +1)q \ge 2(\cl({W}_n) +2 -q) + (\chi+1)q=2\cl({W}_n) +4 + (\chi-1)q .\]
Since $p\le \cl({W}_n)$, we get $q\ge2$, and conclude that
\[d\ge 2\cl({W}_n) + 4 + 2(\chi-1) = 2(\cl({W}_n)+\chi+1).\]

Finally, by Lemma \ref{lem:char_cup_length}, we obtain 
\[d \ge 2(2n-8+1) = 4n-14 > \dim(\gr_{n,4}),\]
and consequently $x_1\dots x_py_1\dots y_q = 0$. This contradiction finishes the proof and shows Theorem \ref{thm:glavna_teorema}.
\end{proof}

\section{Acknowledgements and AI disclosure}

The author would like to thank Branislav Prvulović for carefully reading an earlier draft of the paper and for providing valuable comments which improved the presentation.

AI assistance in this paper was used to correctly conjecture the exact value of $\cl(W_n)$ for general $n$. It was done by providing the AI with the list of the values of $\cl(W_n)$ for $5 \le n \le 128$,  which had previously been computed using the software SageMath \cite{Sage}. No AI was used during the writing of the paper.

\bibliographystyle{amsplain}

\begin{thebibliography}{99}

\bibitem{Berstein}
I.~Berstein, \emph{On the Lusternik--Schnirelmann category of Grassmannians}, Math. Proc. Cambridge Philos. Soc. \textbf{79} (1976), no.~1, 129--134.

\bibitem{CP-cl}
U.~A.~Colovi\'c and B.~I.~Prvulovi\'c, \emph{Cup-length of oriented Grassmann manifolds via Gr\"obner bases}, J. Algebra \textbf{642} (2024), 256--285.

\bibitem{CP}
U.~A.~Colovi\'c and B.~I.~Prvulovi\'c, \emph{Gr\"obner bases in the mod $2$ cohomology of oriented Grassmann manifolds $\widetilde G_{2^t,3}$}, Math. Slovaca \textbf{74} (2024), no.~1, 195--208.

\bibitem{CJP}
U.~A.~Colovi\'c, M.~Jovanovi\'c and B.~I.~Prvulovi\'c, \emph{Cohomology rings of oriented Grassmann manifolds $\gr_{2^t,4}$}, Topology Appl. \textbf{367} (2025), 109318.

\bibitem{DuttaKhare}
S. Dutta and S. S. Khare, \textit{On second Stiefel--Whitney class of
Grassmann manifolds and cuplength},
J. Indian Math. Soc. \textbf{69} (2002), 237--251.

\bibitem{Fukaya}
T.~Fukaya, \emph{Gr\"obner bases of oriented Grassmann manifolds}, Homology Homotopy Appl. \textbf{10} (2008), no.~2, 195--209.

\bibitem{Hiller}
H.~L.~Hiller, \emph{On the cohomology of real Grassmanians}, Trans. Amer. Math. Soc. \textbf{257} (1980), no.~2, 521--533.

\bibitem{JOPS}
M.\,Jovanovi\'c, V.\,Ovaskainen, B.\,I.\,Prvulovi\'c and A.\,Suboti\'c, \emph{Heights of Stiefel-Whitney classes and zero-divisor cup-length of oriented Grassmann manifolds of four-planes}, to appear in Acta Math. Hungar., arXiv:2603.17660 [math.AT], 2026.

\bibitem{Korbas2010}
J.~Korba\v{s}, \emph{The cup-length of the oriented Grassmannians vs a new bound for zero-cobordant manifolds}, Bull. Belg. Math. Soc. Simon Stevin \textbf{17} (2010), 69--81.

\bibitem{Korbas}
J.~Korba\v{s}, \emph{The characteristic rank and cup-length in oriented Grassmann manifolds}, Osaka J. Math. \textbf{52} (2015), 1163--1172.

\bibitem{KorbasRusin}
J.~Korba\v{s} and T.~Rusin, \emph{On the cohomology of oriented Grassmann manifolds}, Homology Homotopy Appl. \textbf{18} (2016), no.~1, 71--84.

\bibitem{Zoki}
Z.~Z.~Petrovi\'c, B.~I.~Prvulovi\'c and M.~Radovanovi\'c, \emph{Characteristic rank of canonical vector bundles over oriented Grassmann manifolds $\widetilde{G}_{3,n}$}, Topology Appl. \textbf{230} (2017), 114--121.

\bibitem{bane-marko}
B.~I.~Prvulovi\'c and M.~Radovanovi\'c, \emph{On the characteristic rank of vector bundles over oriented Grassmannians}, Fund. Math. \textbf{244} (2019), 167--190.

\bibitem{Rusin2017}
T.~Rusin, \emph{A note on the characteristic rank of oriented Grassmann manifolds}, Topology Appl. \textbf{216} (2017), 48--58.

\bibitem{Rusin}
T.~Rusin, \emph{On the cup-length of the oriented Grassmann manifolds $\widetilde G_{n,4}$}, Acta Math. Hungar. \textbf{175} (2025), 127--141.

\bibitem{Stong}
R.~E.~Stong, \emph{Cup products in Grassmannians}, Topology Appl. \textbf{13} (1982), no.~1, 103--113.

\bibitem{Sage}
{The Sage Developers.} {\it The Sage Mathematics Software System (Version 10.10)}, (2026), \url{https://www.sagemath.org}.

\end{thebibliography}

\end{document}